\documentclass[11pt,reqno]{amsart}
\usepackage[letterpaper,margin=1in]{geometry}
\usepackage[dvipsnames]{xcolor}
\usepackage{amsmath,amssymb,amsthm,microtype}

\usepackage{kbordermatrix}
\usepackage[colorlinks = true,
            linkcolor = Fuchsia,
            urlcolor  = ForestGreen,
            citecolor = WildStrawberry,
            anchorcolor = blue]{hyperref}

\usepackage{tikz}
\usetikzlibrary{decorations.markings}

\allowdisplaybreaks[4]
\definecolor{darkred}{rgb}{0.7,0,0}
\newcommand{\defn}[1]{{\color{darkred}\emph{#1}}}
\newcommand{\R}{\mathbb{R}}
\newcommand{\norm}[1]{\lVert #1\rVert}

\newcommand{\tr}{\operatorname{tr}}
\newcommand{\trans}{\mathsf{T}}
\newcommand{\calS}{\mathcal{S}}
\newcommand{\fnorm}[1]{\lVert #1\rVert_{\mathrm F}}
\def\GL{\mathsf{GL}}

\theoremstyle{definition}
\newtheorem{theorem}{Theorem}[section]
\newtheorem{proposition}[theorem]{Proposition}
\newtheorem{lemma}[theorem]{Lemma}
\newtheorem{corollary}[theorem]{Corollary}
\newtheorem{example}[theorem]{Example}

\title[Roundest shadows of parallelepipeds]{Roundest shadows of parallelepipeds}

\author[Mee Seong Im]{Mee Seong Im}

\address{Department of Mathematics, Johns Hopkins University, Baltimore, MD 21218, USA}

\email{\href{mailto:meeseong@jhu.edu}{meeseong@jhu.edu}}

\date{December 19, 2026}



\begin{document}

\begin{abstract}
For a nondegenerate parallelepiped in $\R^3$, every orthogonal shadow that locally maximizes $4\pi A/L^2$, where $A$ is its area and $L$ its perimeter, is a hexagon. Almost every parallelepiped has a unique maximizing plane, but arbitrarily small deformations of a cube can give precisely two, three, or four such planes. For sheared boxes with a $2\times2$ base, we count the maximizing planes for any fixed shift once the box is sufficiently tall and prove uniqueness for a range of unequal displacements whenever the height is at least $2$.
\end{abstract}
\maketitle
\tableofcontents
\setlength{\abovedisplayskip}{4pt plus 2pt minus 1.5pt}
\setlength{\belowdisplayskip}{\abovedisplayskip}
\setlength{\belowdisplayshortskip}{2pt plus 1pt minus 1pt}

\section{Introduction}
\label{sec_intro}

The roundest shadows of a cube are the regular hexagons seen along
its four body diagonals~\cite[Theorem~2.4]{deformedcube}.
We study how the best viewing directions change as we deform
the cube into a parallelepiped.

Let $B$ be a nondegenerate parallelepiped in $\R^3$. For a unit
vector $u\in S^2$, let $P_u$ denote orthogonal projection onto
$H_u = u^\perp$, the plane through the origin perpendicular to $u$.
The \defn{shadow} $P_u B$ has area $A(u)$ and perimeter $L(u)$.
We measure its \defn{roundness} by the isoperimetric quotient
\[
 R(u) = \frac{4\pi A(u)}{L(u)^2}.
\]
Scaling preserves roundness. Of two shadows with the same
perimeter, the rounder one encloses more area.
We call $H_u$ a \defn{maximizing plane} if $R(u)$ is maximal
on $S^2$. Since $P_u = P_{ - u}$, we count the two normals $u$ and
$ - u$ as a single view.

Chakerian and Filliman~\cite{ChakerianFilliman1986} studied extremal
measures of cube projections. Finch~\cite{Finch2012} considered
area and perimeter together for random planar projections.
Jo\'os and L\'angi~\cite{JoosLangi2023} studied isoperimetric problems
for sums of a prescribed number of segments. In our problem, the
shadow is a sum of three segments whose lengths and directions
vary together as we change the view.

Adukoori et al.~\cite[Theorem~5.3]{deformedcube} found precisely
four maximizing planes for the box
$B_\lambda = [ - 1,1]^2\times[ - \lambda,\lambda]$ for every $\lambda>0$.
We shift the top face horizontally by
$(\Delta x,\Delta y) = (2a,2b)$ relative to the bottom face
(Figure~\ref{fig_01}). Let $B_{\lambda,a,b}$ denote the resulting
\defn{sheared box} and $M_\lambda(a,b)$ its maximum roundness.
For the original box, write $M(\lambda) = M_\lambda(0,0)$.
Figure~\ref{fig_02} illustrates how the roundest shadow can
differ from the shadow of largest area.

In Section~\ref{sec_background}, we show that every local maximum
gives a hexagon (Theorem~\ref{thm_hex}). In Section~\ref{sec_regular},
we prove that a regular hexagon can occur only along a body
diagonal and that the number of such views is $0$, $1$, $2$, or
$4$ (Theorem~\ref{thm_diagonals}). We estimate the loss of roundness
and determine which shifts yield regular hexagons (Theorems~\ref{thm_stability} and~\ref{thm_regular}).
In Section~\ref{sec_generic}, we prove that the maximizing plane
is unique for almost every parallelepiped (Theorem~\ref{thm_generic}).
Choose any nonempty subset of the cube's four maximizing planes.
An arbitrarily small deformation can produce one maximizing plane
near each chosen plane and none elsewhere (Theorem~\ref{thm_four}).
When precisely three planes maximize roundness, their shadows
are irregular hexagons. A regular shadow would force all three
to be regular, contrary to Theorem~\ref{thm_diagonals}.
For any parallelepiped, four polynomial systems reduce the search
to at most $400$ critical planes (Theorem~\ref{thm_finite_test}).

In Section~\ref{section_small}, we fix $\lambda>0$ and show that
every sufficiently small nonzero shift decreases the maximum
roundness if $\lambda = 1$ and increases it otherwise
(Corollary~\ref{cor_minmax}). Section~\ref{sec_ties} determines when
a sheared box near the cube has one, two, or four maximizing
planes (Theorem~\ref{thm_near_cube}). For shifts of a fixed,
sufficiently small length, the maximum roundness increases strictly
as the angle with a side of the base grows from $0$ to $\pi/4$
(Theorem~\ref{thm_orientation}).
For each $\lambda>1$, some shifts with positive, unequal components
give at least two maximizing planes (Proposition~\ref{prop_axis_diagonal}).
In Section~\ref{sec_compute}, we fix the shift and vary the height.
For sufficiently tall boxes, the number of maximizing planes
depends only on which components vanish (Theorem~\ref{thm_tall}).
Finally, we prove uniqueness at every height $2\lambda\ge2$ when
$1/4\le 2|b|\le |a|\le5/8$, up to interchanging the axes (Theorem~\ref{thm_unique_unequal}).

\subsection*{Acknowledgments}
The author thanks Arnav Asher for helpful discussions on the geometry of sheared boxes. M.S. Im is grateful to Erin Rowe, Rita Haag, and Shiarra Mae Tinawin in the Dean's Office of the Krieger School of Arts \& Sciences at Johns Hopkins University for their support.
Im was partially supported by Simons Collaboration Award 994328.

\section{Background and the geometry of maximizing shadows}
\label{sec_background}

\subsection{Generators and projected edges}
\label{subsection_edges}
Translating $B$ by $w$ translates its shadow by $P_uw$ without
changing its roundness. We thus center $B$ at the origin.
Let $2h_1,2h_2,2h_3$ be the three edge vectors pointing away
from a common vertex. The \defn{generators} $h_i$ form the
columns of an invertible matrix $G$. The linear map $s\mapsto Gs$
takes the cube $[ - 1,1]^3$ onto $B$, so
\begin{equation}
\label{eq_box}
 B = G[ - 1,1]^3 = \left\{\sum_{i = 1}^3 s_i h_i:\ |s_i|\le1\right\}.
\end{equation}
We use $R_G$ when the dependence on $G$ matters and write
$\mathcal M(G) = \max_{u\in S^2}R_G(u)$. In particular,
$B_{\lambda,a,b}$ has generator matrix
\[
 G = \begin{pmatrix}1&0&a\\0&1&b\\0&0&\lambda\end{pmatrix},
 \qquad \mbox{where }h_1 = e_1,\quad h_2 = e_2,\quad h_3 = (a,b,\lambda).
\]
Its top and bottom faces are squares centered at $\pm h_3$.

For $v\in\R^3$, orthogonal projection is given by
\begin{equation}
\label{eqn_projection}
 P_uv = v - (u\cdot v)u,\qquad P_u = I - uu^\trans.
\end{equation}
For an edge $\overline{vw}$ of $B$, the \defn{projected edge}
is the segment joining $P_uv$ to $P_uw$. It reduces to a point
if $w - v$ is parallel to $u$. Otherwise, it may meet the interior
of the shadow. For instance, when we look along a body diagonal
of a cube, the three edges at either endpoint project to segments
joining the center of the hexagon to three of its vertices.

\begin{figure}[htbp]
\centering
\begin{tikzpicture}[scale=0.65,decoration={
    markings,
    mark=at position 0.99 with {\arrow{>}}}]

\begin{scope}[shift={(0,0)}]

\draw[thin,shade, left color = red!60, right color = pink!25] (0,0) -- (1.5,3) -- (5.5,3) -- (4,0) -- (0,0);

\draw[thin,shade, bottom color = blue!50, top color = green!30] (4,0) -- (6.5,1.5) -- (8,4.5) -- (5.5,3) -- (4,0);

\draw[thin,shade, left color = orange!60, right color = yellow!30] (1.5,3) -- (5.5,3) -- (8,4.5) -- (4,4.5) -- (1.5,3);

\draw[thick] (0,0) -- (1.5,3);

\draw[thick] (4,0) -- (5.5,3);

\draw[thick] (0,0) -- (4,0);

\draw[thick] (1.5,3) -- (5.5,3);

\begin{scope}[shift={(2.5,1.5)}]

\draw[thick,dashed] (0,0) -- (1.5,3);

\draw[thick] (4,0) -- (5.5,3);

\draw[thick,dashed] (0,0) -- (4,0);

\draw[thick] (1.5,3) -- (5.5,3);

\end{scope}

\draw[thick] (5.5,3) -- (8,4.5);

\draw[thick] (1.5,3) -- (4,4.5);

\draw[thick] (4,0) -- (6.5,1.5);

\draw[thick,dashed] (0,0) -- (2.5,1.5);

\filldraw[thick] (4,2.25) circle[radius=1.5mm];

\node at (4.55,2.3) {$0$};

\draw[thick,<->] (9,1.5) -- (9,4.5);

\node at (9.75,3) {$2\lambda$};

\end{scope}

\begin{scope}[shift={(13,0)}]

\draw[thick,dashed] (0,0) rectangle (3.5,3.5);

\draw[thick,MidnightBlue] (2.25,1) rectangle (5.75,4.5);

\filldraw[thick] (1.75,1.75) circle[radius=1.5mm];

\filldraw[thick,MidnightBlue] (4,2.75) circle[radius=1.5mm];

\draw[thick,->] (-0.5,-0.5) -- (2,-0.5);

\draw[thick,->] (-0.5,-0.5) -- (-0.5,2);

\node at (2.5,-0.5) {$x$};

\node at (-0.5,2.5) {$y$};

\draw[thick,->] (1.75,1.75) -- (3.95,1.75);

\draw[thick,->] (4,1.75) -- (4,2.55);

\node at (2.85,2.15) {$\Delta x$};

\node at (4.70,2.10) {$\Delta y$};

\end{scope}

\end{tikzpicture}
\caption{A sheared box of height $2\lambda$ centered at $0$ (left)
and its two square faces seen from above (right). The dashed square
is the lower face. The arrows show the horizontal displacements
$\Delta x$ and $\Delta y$ between the face centers.}
\label{fig_01}
\end{figure}

\subsection{Area, perimeter, and the number of sides}
Following~\cite{deformedcube}, we call $g_i = P_u h_i$ the
\defn{generators of the shadow}. Projecting \eqref{eq_box} gives
\[
 P_u B = [ - g_1,g_1] + [ - g_2,g_2] + [ - g_3,g_3].
\]
Each segment is a translate of a projected edge. In this
\defn{Minkowski sum}, we add one point from each segment.
The shadow is centrally symmetric and spans $H_u$ since the
$h_i$ span $\R^3$.

Shephard~\cite{Shephard1974} computed volumes of sums of segments
by decomposing them into parallelotopes. For the formulas below,
see also Jo\'os and L\'angi~\cite{JoosLangi2023}. We use the face normals
\[
 f_1 = h_2\times h_3,\qquad f_2 = h_3\times h_1,\qquad f_3 = h_1\times h_2.
\]

\begin{proposition}
\label{prop_formulas}
The shadow of $B$ has area $4N(u)$ and perimeter $4D(u)$, where
\[
 N(u) = \sum_{i = 1}^3|f_i\cdot u|,\qquad
 D(u) = \sum_{i = 1}^3\norm{g_i} = \sum_{i = 1}^3\norm{u\times h_i}.
\]
The shadow is a hexagon if all three $f_i\cdot u$ are nonzero
and a parallelogram otherwise. For the sheared box $B_{\lambda,a,b}$,
\begin{align}
\label{eq_N}
 N(u) & = |\lambda u_1 - au_3| + |\lambda u_2 - bu_3| + |u_3|,\\
\label{eq_D}
 D(u) & = \sqrt{1 - u_1^2} + \sqrt{1 - u_2^2}
       + \sqrt{a^2 + b^2 + \lambda^2 - (au_1 + bu_2 + \lambda u_3)^2}.
\end{align}
For every $B$, the roundness has a maximum on $S^2$ and satisfies
\begin{equation}
\label{eqn_R}
 R(u) = \pi \frac{N(u)}{D(u)^2}.
\end{equation}
\end{proposition}

\begin{proof}
Discard zero segments and combine parallel ones by adding their
lengths. Each remaining segment gives two opposite sides, since
on a supporting line parallel to it, the other segments contribute
only endpoints. All other supporting lines meet a single vertex.
Thus, $L(u) = 4\sum_i\norm{g_i}$. Since
$\norm{g_i}^2 = \norm{u\times h_i}^2 = \norm{h_i}^2 - (u\cdot h_i)^2$,
we obtain \eqref{eq_D}.

For $v,w\in H_u$, let $\omega_u(v,w) = u\cdot(v\times w)$.
By \eqref{eqn_projection}, $\omega_u(g_i,g_j) = u\cdot(h_i\times h_j)$.
If all three determinants are nonzero, we have three distinct
directions. Otherwise, we have two since the $g_i$ span $H_u$.

Relabel so that $g_1,g_2$ are linearly independent. Their segments
sum to a parallelogram of area $4|\omega_u(g_1,g_2)|$.
For $g_3\ne0$, the third segment lengthens each nonempty slice
parallel to $g_3$ by $2\norm{g_3}$. The area increases by this
length times the perpendicular width
$2(|\omega_u(g_1,g_3)| + |\omega_u(g_2,g_3)|)/\norm{g_3}$.
Thus, even when $g_3 = 0$,
\[
 A(u) = 4\sum_{1\le i<j\le3}|\omega_u(g_i,g_j)| = 4N(u).
\]
For the sheared box, the normals $\lambda e_1 - ae_3$,
$\lambda e_2 - be_3$, and $e_3$ give \eqref{eq_N}.
For $a = b = 0$, these are the formulas in
\cite[Proposition~2.2]{deformedcube}. Since $D(u)>0$, $R$ is
continuous on $S^2$ and has a maximum by compactness.
\end{proof}

\subsection{Hexagons at local maxima}
\label{section_six}

\begin{theorem}
\label{thm_hex}
For every nondegenerate parallelepiped in $\R^3$, the shadow at
each local maximum of $R$ on $S^2$ is a hexagon.
\end{theorem}

\begin{proof}
Suppose the shadow at $u$ is a parallelogram, the only other
possibility by Proposition~\ref{prop_formulas}.
For a unit vector $d\in H_u$, let
$\gamma(t) = u\cos t + d\sin t$ and $F(t) = \log R(\gamma(t))$.
A local maximum requires $F'_ - (0)\ge0\ge F'_ + (0)$. We will
choose $d$ so that the right derivative exceeds the left.

Write $N = N(u)$ and $D = D(u)$. Nonzero terms vary smoothly
along $\gamma$. A vanishing area term becomes $|f_i\cdot d|\,|\sin t|$.
A projected length vanishes only for $h_i$ parallel to $u$, when
$\norm{\gamma(t)\times h_i} = \norm{h_i}|\sin t|$.
Let $\alpha,\beta$ be the total coefficients of $|\sin t|$ in
$N(\gamma(t)),D(\gamma(t))$, respectively. By \eqref{eqn_R},
\begin{equation}
\label{eqn_tilt}
 \frac{F'_ + (0) - F'_ - (0)}{2} = \frac{\alpha}{N} - \frac{2\beta}{D}.
\end{equation}

If all three projected generators are nonzero, then $\beta = 0$.
Choose $i$ with $f_i\cdot u = 0$. Taking $d = f_i/\norm{f_i}$ gives
$\alpha\ge\norm{f_i}>0$.

Now suppose that one projected generator is zero, say $g_3 = 0$.
Since the $g_i$ span $H_u$, the other two generators are linearly
independent. Thus, $N = |\omega_u(g_1,g_2)|$ and $D = \norm{g_1} + \norm{g_2}$.
Here, $h_3 = \pm\norm{h_3}u$, so $\beta = \norm{h_3}>0$.
Since $2N/D\le 2\norm{g_1}\norm{g_2}/D\le D/2$, it suffices by
\eqref{eqn_tilt} to make $\alpha/\beta>D/2$. We have
\[
 \frac{\alpha}{\beta}
 = \frac{|f_1\cdot d| + |f_2\cdot d|}{\norm{h_3}}
 = |\omega_u(d,g_1)| + |\omega_u(d,g_2)|.
\]
Choose $w$ of maximal length among $g_1 + g_2$ and $g_1 - g_2$.
Take $d$ perpendicular to $w$ in $H_u$.
By the triangle inequality and the parallelogram law, we have
\[
 \frac{\alpha}{\beta}\ge |\omega_u(d,w)| = \norm w
 \ge\sqrt{\norm{g_1}^2 + \norm{g_2}^2}
 \ge\frac{D}{\sqrt2}>\frac D2.
\]
In both cases, $F'_ + (0)>F'_ - (0)$, which rules out a local maximum.
\end{proof}

\subsection{From the sphere to four triangles}
\label{section_pyramid}
The pyramid with base vertices $\pm h_1,\pm h_2$ and apex $h_3$
has four triangular faces $T_{pq}$ with vertices $ph_1,qh_2,h_3$,
where $p,q\in\{ - 1,1\}$. Let $d_G = |\det G|$,
$r_i(v) = \norm{v\times h_i}$, and $D(v) = \sum_i r_i(v)$.
Each point of $T_{pq}$ has the form
\begin{equation}
\label{eqn_point}
 v = sp h_1 + tq h_2 + (1 - s - t)h_3,\qquad \mbox{where }s,t\ge0\mbox{ and }s + t\le1.
\end{equation}

\begin{proposition}
\label{prop_triangle}
For $\Phi(v) = d_G\norm v/D(v)^2$, we have
\begin{equation}
\label{eqn_triangles}
 R_G(v/\norm v) = \pi\Phi(v),\quad \mbox{where }v\in T_{pq},\quad\mbox{and}\quad
 \mathcal M(G) = \pi\max_{p,q = \pm1}\max_{v\in T_{pq}}\Phi(v).
\end{equation}
Each maximizing plane corresponds to a single point in the
interior of one of the four triangles.
\end{proposition}

\begin{proof}
Choose the sign of $u$ so that $G^{ - 1}u = (x,y,z)$ has $z\ge0$.
Then $v = u/(|x| + |y| + z)$ lies on $T_{pq}$ for $px,qy\ge0$.
Since $f_i\cdot h_j = (\det G)\delta_{ij}$, \eqref{eqn_point} gives
\[
 (|f_1\cdot v|,|f_2\cdot v|,|f_3\cdot v|) = d_G(s,t,1 - s - t).
\]
Thus, $N(v/\norm v) = d_G/\norm v$, giving \eqref{eqn_triangles}
by homogeneity of $D$. On the boundary, a dot product vanishes,
so Theorem~\ref{thm_hex} excludes a maximum.
In the interior, $z>0$ fixes the sign of $u$, and $x,y$ determine $p,q$.
\end{proof}

\section{Regular hexagons and the loss of roundness}
\label{sec_regular}

The polygonal isoperimetric inequality gives $L^2\ge 4k\tan(\pi/k)A$
for a convex $k$-gon, with equality precisely for regular polygons
\cite{Bogosel2023}. Since a parallelogram has roundness at most $\pi/4$,
every shadow satisfies
\[
 R_G(u)\le m_6 := \frac{\pi}{2\sqrt3},
\]
with equality precisely for a regular hexagon.

\subsection{Regularity along a body diagonal}
We represent the four body diagonals of the cube by the unit vectors
\[
 \calS = \{(p,q,1)/\sqrt{3}: p, q \in \{ - 1,1\}\}.
\]
The body diagonals of $B$ lie on the lines $\R Gs$ for $s\in\calS$.
Let $K = (G^\trans G)^{ - 1}$ be the inverse Gram matrix and $x$
the unit direction corresponding to $u$ in cube coordinates. Write
\[
 x = \frac{G^{ - 1}u}{\norm{G^{ - 1}u}},\qquad T_x = P_x K P_x.
\]

\begin{theorem}
\label{thm_diagonals}
The shadow is a regular hexagon precisely when $u$ is parallel
to $Gs$ for some $s\in\calS$ satisfying
\begin{equation}
\label{eq_circle}
 P_s K P_s = \mu P_s,
\end{equation}
where $\mu$ is the middle eigenvalue of $K$. The number of planes
giving regular hexagons is $0$, $1$, $2$, or $4$. There are four
if and only if $B$ is a cube.
\end{theorem}

\begin{proof}
Let $Q = G^\trans P_u G$ be the Gram matrix of the projected
generators and let $E = Q/\tr Q$. The kernel of $Q$ is $\R x$.
Since $QK = I - (G^\trans u)(G^{ - 1}u)^\trans$, we have
$QT_x = QKP_x = P_x$. Thus, $Q$ and $T_x$ are inverses on $x^\perp$.
If $Q$ has eigenvalues $\alpha,\beta$ on this plane, then
$T_x$ has eigenvalues $1/\alpha,1/\beta$ in the same basis. Hence
\begin{equation}
\label{eq_inverse}
 E = P_x - \frac{T_x}{\tr T_x}.
\end{equation}

By Proposition~\ref{prop_formulas} and its proof, a hexagonal shadow
has side lengths $2\norm{g_i}$ in opposite pairs. It is regular
precisely when the $g_i$ have equal lengths and, after sign changes,
make pairwise angles of $2\pi/3$. The normalized Gram matrix then
has entries $1/3$ on the diagonal and $ - 1/6$ elsewhere.
Undoing the sign changes gives the equivalent condition
$E = P_s/2$ for some $s\in\calS$. Comparing kernels gives $x = \pm s$.
By \eqref{eq_inverse}, the remaining condition is that
$y^\trans Ky$ be a constant multiple of $\norm y^2$ on $s^\perp$.

Order an orthonormal eigenbasis of $K$ by increasing eigenvalue.
The plane $s^\perp$ meets the span of the first two eigenvectors
in a nonzero vector, so the multiple is at most $\mu$. The last
two eigenvectors give the reverse inequality.

For each $s$ satisfying \eqref{eq_circle}, the polynomial $y^\trans(K - \mu I)y$
vanishes on $s^\perp$ and is therefore divisible by $s\cdot y$.
A nonzero quadratic has at most two distinct linear factors up to
scale. If the polynomial is zero, $G$ is a scalar multiple of an
orthogonal matrix, so the solid is a cube and all four shadows are regular.
\end{proof}

\begin{example}
\label{ex_counts}
A nonscalar diagonal $K$ gives no regular hexagon. Applying
\eqref{eq_circle} to $s_j e_i - s_i e_j$ would give $K_{ii} + K_{jj} = 2\mu$
for all $i<j$, forcing $K = \mu I$.
For distinct $s,t\in\calS$, the matrices
\[
 I + ss^\trans,\qquad I + \tfrac14(st^\trans + ts^\trans),\qquad I
\]
give one, two, and four planes, respectively. For the first two,
the quadratic form on $s^\perp$ gives
$\mu = 1$, and the linear factors above give the counts. All three
are positive definite, so we may take $G = K^{ - 1/2}$.
\end{example}

\begin{example}
\label{ex_list_doubled}
Even when no two edges at a vertex are perpendicular, the shadow
can be a regular hexagon. Let $v = (1,1,1)$ and take any linearly
independent triple
\[
 h_1 = e_1 + s v,\quad h_2 = e_2 + t v,\quad h_3 = \delta e_3 + r v,
 \qquad \mbox{where }\delta\in\{ - 1,1\}.
\]
Projection along $v$ removes the multiples of $v$, so the three
centered segments give the cube's regular hexagon. For $s = t = r = \delta = 1$,
we have $\det G = 4$ and $h_i\cdot h_j = 5$ whenever $i\ne j$.
\end{example}

\subsection{Uniform estimate}
Hurwitz~\cite{Hurwitz1902} used Fourier series to prove the planar
isoperimetric inequality. Bonnesen~\cite{Bonnesen1921} bounded the
deficit for convex sets in terms of the inradius and circumradius.
Fusco, Maggi, and Pratelli~\cite{FMP2008} proved a sharp quantitative
inequality for sets in Euclidean space. Indrei and Nurbekyan~\cite{IndreiNurbekyan2015}
and Indrei~\cite{Indrei2016} gave quantitative inequalities for
polygons.

To measure how close the shadow is to a regular hexagon, let
\[
 Z_x = \frac{T_x}{\tr T_x} - \frac{P_x}{2},\qquad
 \delta_G(u)^2 = \min_{s\in\calS}\fnorm{P_x - P_s}^2 + \fnorm{Z_x}^2,
\]
where $\fnorm{\cdot}$ is the Frobenius norm. The first term measures
the angle to the nearest body diagonal in cube coordinates.
The second measures the gap between the eigenvalues of $T_x$
on $x^\perp$ after we normalize them to sum to one.

\begin{theorem}
\label{thm_stability}
There are positive constants $c$ and $C$, independent of $G$
and $u$, such that for every invertible $G$ and every unit
vector $u$,
\[
 c\,\delta_G(u)^2 \le 1 - \frac{R_G(u)}{m_6}
 \le C\,\delta_G(u)^2.
\]
At every view that gives a regular hexagon, the Hessian of $R_G$ on the sphere is negative definite.
\end{theorem}

\begin{proof}
Let $d = \min_{s\in\calS}\fnorm{E - P_s/2}$, with $E$ as in
\eqref{eq_inverse}. We write $X\asymp Y$ if $cY\le X\le CY$
for positive constants independent of $G$ and $u$.
Since $E = P_x/2 - Z_x$, we have $d\le 2\delta_G(u)$.
For a minimizing $s$, the identity $Ex = 0$ gives
\[
 \fnorm{P_x - P_s} = \sqrt2\norm{P_sx}\le 2\sqrt2\,d.
\]
The triangle inequality then bounds $\fnorm{Z_x}$ by $(1 + \sqrt2)d$. Thus, $d\asymp\delta_G(u)$.

To compare the deficit with $d^2$ near a regular hexagon, choose
signs and order the projected generators along a semicircle.
Rescale them so that $D = 3$. Write their lengths as $1 + a_i$
and the successive angular gaps as $\pi/3 + b_i$, counting the last
gap up to the negative of the first generator. Both triples of
errors sum to zero. With indices taken modulo three, let
$h^2 = \sum_i(a_i^2 + b_i^2)$. Then
\[
 N = \sum_i(1 + a_i)(1 + a_{i + 1})\sin(\pi/3 + b_i),\qquad
 \frac{3\sqrt3}{2} - N
 = \frac{\sqrt3}{4}h^2 + \frac12\sum_i a_{i + 2}b_i + O(h^3).
\]
The mixed term has absolute value at most $h^2/4$, so the
quadratic part is at least $(\sqrt3 - 1)h^2/4$. Since $D = 3$,
we obtain $1 - R_G(u)/m_6\asymp h^2$.
For fixed signs and order, $E$ depends smoothly on the lengths
and gaps. Conversely, its diagonal entries determine the lengths
up to scale, which $D = 3$ fixes. The normalized inner products
determine the gaps smoothly near a regular hexagon.
Thus, $h\asymp d$ near each $P_s/2$.

Now rescale the projected generators so that their Gram matrix
is $E$. This preserves roundness. The positive semidefinite
matrices of trace one and rank at most two form a compact set.
Here, $N$ and $D$ are sums of square roots of principal minors
of orders two and one, respectively. Thus, roundness extends
continuously to this set, with value zero at rank one. Outside
the four neighborhoods, both $d^2$ and the deficit are bounded
away from zero, so the comparison is uniform.

Finally, $u\mapsto x$ is a diffeomorphism. Near a regular view
$u_0$, the first term of $\delta_G(u)^2$ is therefore at least
$c_G\norm{u - u_0}^2$ for some $c_G>0$. Along every unit speed
great circle through $u_0$, Taylor's formula now gives a strictly
negative second derivative of $R_G$ at $u_0$.
\end{proof}

\subsection{Regular hexagons for sheared boxes}
\label{sec_shear_regular}
\begin{theorem}
\label{thm_regular}
The maximum $M_\lambda(a,b)$ is $m_6$ if and only if
\begin{equation}
\label{eqn_locus}
 |a| = |b| = |\lambda - 1|\qquad\text{or}\qquad
 |a| = |b| = \lambda + 1.
\end{equation}
The unit normals giving a regular hexagon are precisely
\begin{equation}
\label{eq_normals}
  \pm\frac{(p,q,1)}{\sqrt3}
  \quad
  \text{with}
  \quad
  (a,b) = (\lambda - \delta)(p,q), \qquad
  \mbox{where }p,q, \delta \in \{ - 1,1\}.
\end{equation}
Each box satisfying \eqref{eqn_locus} has one maximizing projection
plane, except for the unsheared cube, which has four.
If neither condition in \eqref{eqn_locus} holds, every maximizing
shadow is an irregular hexagon.
\end{theorem}

\begin{proof}
For a regular hexagon, $g_1 = P_u e_1$ and $g_2 = P_u e_2$ have
equal lengths, so $u_1^2 = u_2^2$. Their lines meet at $60^\circ$, giving
\[
 \frac12 = \frac{|g_1\cdot g_2|}{\norm{g_1}\norm{g_2}}
        = \frac{u_1^2}{1 - u_1^2}.
\]
Up to sign, $u = (p,q,1)/\sqrt3$. In this view, the three projected
coordinate vectors generate the cube's regular hexagon. The first
two determine the third centered segment uniquely, so regularity
is equivalent to $P_u h_3 = \delta P_u e_3$ for some $\delta = \pm1$.
Thus, $h_3 - \delta e_3 = (\lambda - \delta)(p,q,1)$, giving
\eqref{eq_normals} and \eqref{eqn_locus}.
Since $|\lambda - 1|<\lambda + 1$, the shift determines $\delta$.
It also determines $p,q$ unless $\lambda = \delta$, which gives
the unsheared cube. If \eqref{eqn_locus} fails, the hexagons given by
Theorem~\ref{thm_hex} cannot be regular.
\end{proof}

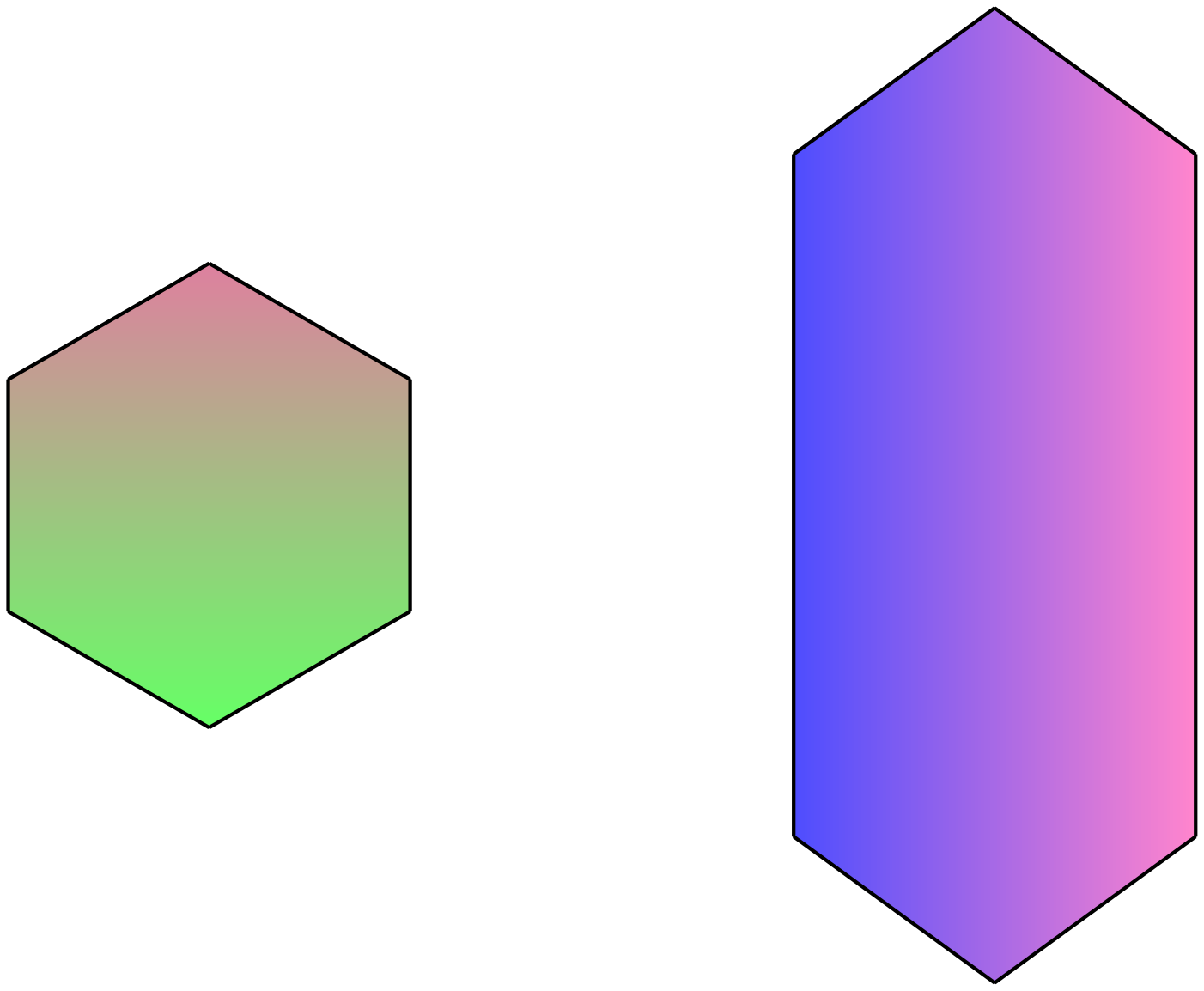
\begin{figure}[htbp]
\centering
\begin{tikzpicture}[scale=0.55,decoration={
    markings,
    mark=at position 0.99 with {\arrow{>}}}]

\begin{scope}[shift={(0,0)}]

\draw[thin,shade,bottom color=green!60, top color=purple!50] (0,3.25) -- ({3.25*sqrt(3)/2},1.625) -- ({3.25*sqrt(3)/2},-1.625) -- (0,-3.25) -- ({-3.25*sqrt(3)/2},-1.625) -- ({-3.25*sqrt(3)/2},1.625) -- (0,3.25);

\draw[thick]
    ({3.25*sqrt(3)/2},1.625)
    -- ({3.25*sqrt(3)/2},-1.625);

\draw[thick]
    ({-3.25*sqrt(3)/2},1.625)
    -- ({-3.25*sqrt(3)/2},-1.625);

\draw[thick]
    ({-3.25*sqrt(3)/2},1.625) -- (0,3.25);

\draw[thick]
    ({-3.25*sqrt(3)/2},-1.625) -- (0,-3.25);

\draw[thick]
    ({3.25*sqrt(3)/2},1.625) -- (0,3.25);

\draw[thick]
    ({3.25*sqrt(3)/2},-1.625) -- (0,-3.25);

\node at (0,-8.1) {Largest roundness};

\end{scope}

\begin{scope}[shift={(11,0)}]

\pgfmathsetmacro{\W}{3.25*sqrt(3)/2}
\pgfmathsetmacro{\M}{3.25*7/2*sqrt(3/17)}
\pgfmathsetmacro{\T}{3.25*5*sqrt(3/17)}

\draw[thin,shade,left color= blue!70, right color=WildStrawberry!50]
    (0,\T)
    -- (\W,\M)
    -- (\W,-\M)
    -- (0,-\T)
    -- (-\W,-\M)
    -- (-\W,\M)
    -- cycle;

\draw[thick]
    (\W,\M) -- (\W,-\M);

\draw[thick]
    (-\W,\M) -- (-\W,-\M);

\draw[thick]
    (-\W,\M) -- (0,\T);

\draw[thick]
    (-\W,-\M) -- (0,-\T);

\draw[thick]
    (\W,\M) -- (0,\T);

\draw[thick]
    (\W,-\M) -- (0,-\T);

\node at (0,-8.1) {Largest area};

\end{scope}

\end{tikzpicture}
\caption{Two shadows of $B_{2,1,1}$ drawn to the same scale. The view along $(1,1,1)$ gives the roundest shadow, a regular hexagon (left). The view along $( - 2, - 2,3)$ maximizes area (right). In these orientations, both shadows have width $2\sqrt2$, the length of a diagonal of the square base.}
\label{fig_02}
\end{figure}

\subsection{Largest area for a sheared box}
By \eqref{eq_N}, $N(u)$ is the largest dot product of $u$ with one of the eight vectors
\[
 (\sigma_1\lambda,\sigma_2\lambda,\sigma_3 - \sigma_1a - \sigma_2b),
 \qquad \mbox{where }\sigma_i\in\{ - 1,1\}.
\]
By Cauchy--Schwarz, the area is largest in the direction of a
longest such vector. Its last coordinate has magnitude $1 + |a| + |b|$,
so
\begin{equation}
\label{eq_maxarea}
       \max_{u\in S^2} A(u) = 4\sqrt{2\lambda^2 + (1 + |a| + |b|)^2}.
\end{equation}
\begin{example}
\label{ex_doubled}
For $\lambda = 2$, the shifts $(\Delta x,\Delta y) = (2,2)$
and $(6,6)$ illustrate the two cases of \eqref{eqn_locus}.
Both give the same regular hexagon along $v = (1,1,1)$, since the corresponding edge vectors are
\[
 (2,2,4) = (0,0,2) + 2v,\qquad (6,6,4) = - (0,0,2) + 6v.
\]
The two edge vectors have opposite projections, so the centered
segments coincide, as in Example~\ref{ex_list_doubled}.
The hexagon has side length
$2\sqrt{2/3}$, area $4\sqrt3$, and perimeter $4\sqrt6$.
For the first shift, the largest area is $4\sqrt{17}$
by \eqref{eq_maxarea} (Figure~\ref{fig_02}).
\end{example}

\section{Multiplicity of maximizing planes}
\label{sec_generic}

On $\GL_3(\R)$, \defn{almost every} refers to Lebesgue measure on
the nine matrix entries. We call a view and its plane \defn{critical}
if the shadow is a hexagon and the derivative of $R_G$ on the
sphere vanishes there.

\begin{lemma}
\label{lem_continuation}
Suppose every global maximum of $R_{G_0}$ is nondegenerate,
meaning that its Hessian on the sphere is negative definite.
As $G$ varies near $G_0$, each maximizing plane for $G_0$
continues to a unique nearby local maximum that depends analytically
on $G$. These local maxima include all global maxima for $G$.
\end{lemma}

\begin{proof}
At each maximizing view, the shadow is a hexagon by
Theorem~\ref{thm_hex}, so $R_G(u)$ is analytic in $(G,u)$ nearby
by Proposition~\ref{prop_formulas}. The implicit function theorem
gives a unique nearby critical point whose Hessian remains negative
definite. The original maxima are isolated and form a compact set,
so there are finitely many. If $G_j\to G_0$ had maximizing normals
outside these neighborhoods, a subsequence would converge to another
maximizing normal for $G_0$, a contradiction.
\end{proof}

\subsection{Differentiability and uniqueness}
For a hexagonal shadow, let $Y = Y(G,u)$ represent the derivative
with respect to $G$, so that
\[
 \left.\frac{d}{dt}R_{G + tH}(u)\right|_{t = 0}
   = \tr(Y^\trans H).
\]

\begin{lemma}
\label{lem_derivative}
Suppose $u$ is a critical view. Then $YG^\trans$ is symmetric
with trace zero. If the shadow is regular, $Y = 0$. Otherwise,
the columns of $Y$ span $H_u$.
\end{lemma}

\begin{proof}
Adding a multiple of $u$ to any generator leaves its projection
unchanged, so $u^\trans Y = 0$. Scaling $G$ leaves roundness
unchanged, so $\tr(YG^\trans) = 0$. For any orthogonal matrix $O$,
we have $R_{OG}(u) = R_G(O^\trans u)$. At a critical view,
differentiating along rotations at the identity gives
$\tr(Y^\trans A G) = 0$ for every skew symmetric $A$.
Thus, $YG^\trans$ is symmetric and its image lies in $H_u$.
If it is nonzero, the trace condition forces its rank to be two.
Its image is then $H_u$, as is the image of $Y$ since $G$ is invertible.

For a regular hexagon, $Y = 0$ since $R_G(u)$ reaches the upper
bound $m_6$. Conversely, if $Y = 0$, then $N/D^2$ is stationary
as we vary each projected generator in $H_u$. Choose signs and
list the generators in positive angular order along a semicircle
as $v_1,v_2,v_3$. Let $(g_1,g_2,g_3) = (v_1,v_3, - v_2)$.
The three cyclic determinants $\omega_u(g_i,g_{i + 1})$ are now
positive and sum to $N$. Differentiating with respect to $g_i$
and reading the indices modulo three gives
\[
 (g_{i + 1} - g_{i + 2})\times u = \nabla_{g_i}N
 = \frac{2N}{D}\frac{g_i}{\norm{g_i}}.
\]
Thus, the triangle with vertices $g_i$ has all sides of length
$2N/D$, and its altitudes pass through the origin. It is equilateral
and centered at the origin, so the shadow is regular.
\end{proof}

\begin{theorem}
\label{thm_generic}
The function $\mathcal M$ is differentiable at $G$ if and only if
there is a unique maximizing plane or $\mathcal M(G) = m_6$.
On an open set of full measure in $\GL_3(\R)$, the maximizing plane is
unique, its shadow is irregular, and the Hessian on the sphere is
negative definite. On this set, both the plane and $\mathcal M$
depend real analytically on $G$.
\end{theorem}

\begin{proof}
For any maximizing normal $u$, the function
$H\mapsto\mathcal M(H) - R_H(u)$ has a minimum at $G$. If $\mathcal M$
is differentiable at $G$, its derivative is thus represented by
$Y(G,u)$ for every such $u$. If $\mathcal M(G)<m_6$, the columns
of this matrix span $H_u$ by Lemma~\ref{lem_derivative}, so the
maximizing plane is unique.

Conversely, at a regular maximum, $Y = 0$, so the bounds
$R_{G + H}(u)\le\mathcal M(G + H)\le m_6$ give differentiability with
derivative zero. If the maximizing plane $H_u$ is unique, choose
maximizing normals $u_H$ for $G + H$ with $u_H\cdot u\ge0$. Compactness gives
$u_H\to u$, and
\[
 R_{G + H}(u) - R_G(u)
 \le\mathcal M(G + H) - \mathcal M(G)
 \le R_{G + H}(u_H) - R_G(u_H).
\]
Both bounds have linear part $\tr(Y(G,u)^\trans H)$ by joint
smoothness near $(G,u)$.

We now exclude three sets of measure zero. First, for each
$s\in\calS$, clearing denominators in
$2P_sKP_s = \tr(P_sKP_s)P_s$ gives polynomial equations in $G$.
By Example~\ref{ex_counts}, these equations do not hold identically,
so the matrices giving a regular hexagon form a set of measure zero.

Second, at an irregular critical view, the two equations $\partial_u R_G = 0$
in local coordinates have derivative of rank two in $G$.
To see this, vary $G$ in the fixed direction $uv^\trans$ for
$v\in\R^3$. For $w\in H_u$, differentiating $z^\trans Y(G,z) = 0$
at $z = u$ gives the mixed derivative
\[
 \partial_w\bigl(u^\trans Y(G,z)v\bigr)\big|_{z = u} = - w\cdot Y(G,u)v.
\]
As $v$ varies, these forms span all linear functionals on $H_u$
by Lemma~\ref{lem_derivative}. The irregular critical pairs therefore form a smooth manifold
of dimension nine. The kernel of the differential of the projection
$(G,u)\mapsto G$ consists of the pairs $(0,w)$ with $w$ in the
kernel of the Hessian in $u$. Thus, the projection is singular
precisely when this Hessian is singular. By Sard's theorem~\cite{Sard1942},
the corresponding matrices have measure zero.

Finally, suppose distinct nondegenerate critical planes $H_u,H_v$
give irregular shadows of equal roundness. The implicit function theorem
gives two analytic families of planes near $G$. By stationarity,
the two values have gradients $Y(G,u)$ and $Y(G,v)$. Their
column spaces are $H_u$ and $H_v$, so the gradients differ.
Thus, equality defines a smooth hypersurface. The space of such triples
$(G,u,v)$ is second countable, so countably many neighborhoods
suffice. The union of the hypersurfaces has measure zero.

Outside these exceptional sets, the maximizing normal is unique
up to sign and the Hessian is negative definite. Since $\mathcal M(G)<m_6$ holds nearby by
continuity, Lemma~\ref{lem_continuation} gives openness and
analytic dependence.
\end{proof}

\subsection{Maximizing planes near the cube}
\begin{theorem}
\label{thm_four}
Fix disjoint neighborhoods of the cube's four maximizing planes.
For $G$ sufficiently close to $I$, all maximizing planes lie in
these neighborhoods, with at most one in each.
For any nonempty selection of these neighborhoods, we can take
$G$ arbitrarily close to $I$ so that precisely the chosen
neighborhoods contain a maximizing plane and every maximizing
shadow is irregular.
\end{theorem}

\begin{proof}
By Theorem~\ref{thm_stability} and Lemma~\ref{lem_continuation},
the four maxima of the cube continue to four local maxima with
analytic values $V_{pq}(G)$, indexed by $(p,q,1)/\sqrt3$. These
include every global maximum near $I$.

For a positive diagonal matrix $G_0$ near $I$, reflections make
the four values equal. Let $u$ denote the maximizing normal near
$(1,1,1)/\sqrt3$ and let $S = Y(G_0,u)G_0^\trans$. For nonscalar
$G_0$, the shadow is irregular by Example~\ref{ex_counts}.
By Lemma~\ref{lem_derivative}, $S$ is nonzero and symmetric with
$Su = 0$. Since all coordinates of $u$ are nonzero, $S$ cannot be
diagonal.

Permuting the coordinates and generators together permutes the
three analytic functions $S_{12},S_{13},S_{23}$ of the diagonal
entries of $G_0$. If one vanished identically, all would, forcing
$S$ to be diagonal. Thus, each is nonzero on an open dense subset of a small ball about $I$
in the diagonal matrices. Choose $G_0$ in their intersection.

Write $G = (I + H)G_0$ with $H$ symmetric and
diagonal entries zero. Conjugation by $\operatorname{diag}(p,q,1)$
fixes $G_0$ and carries the branch indexed by $( + , + )$ to the
branch indexed by $(p,q)$. At $H = 0$,
\[
 dV_{pq} = 2\bigl(pq S_{12}\,dH_{12}
                  + p S_{13}\,dH_{13} + q S_{23}\,dH_{23}\bigr).
\]
Since $1,p,q,pq$ are linearly independent functions of the sign
pair and $S_{12}S_{13}S_{23}\ne0$, the map from the three free
entries of $H$ to the three differences from $V_{ + + }$ has
invertible derivative. By the inverse
function theorem, we can prescribe small differences so that
precisely the chosen branches share the largest value. All four
shadows remain irregular by continuity.
\end{proof}

\subsection{Uniform bound on the number of critical planes}
\label{sec_finite}
Fix $G$ and return to the four triangles of
Section~\ref{section_pyramid}. On $T_{pq}$, let
\[
 w_1 = ph_1 - h_3,\quad w_2 = qh_2 - h_3,\quad
 A_i = \norm{h_i}^2 I - h_i h_i^\trans,\quad \tau = v\cdot v.
\]
With $v = h_3 + sw_1 + tw_2$ and $D = r_1 + r_2 + r_3$, consider the system
\begin{equation}
\label{eq_critical_system}
 \begin{aligned}
 r_i^2 & = v\cdot A_i v, &&\mbox{where }i = 1,2,3,\\
 2\tau\sum_{i = 1}^3(w_j\cdot A_i v)\prod_{k\ne i} r_k
      & = D(w_j\cdot v)r_1r_2r_3, &&\mbox{where }j = 1,2.
 \end{aligned}
\end{equation}

\begin{theorem}
\label{thm_finite_test}
Every nondegenerate parallelepiped has at most $400$ critical
planes. To find all maximizing planes, solve
\eqref{eq_critical_system} for each sign pair, keeping only real
solutions with $s,t>0$, $s + t<1$ and $r_i>0$. The points with the
largest $\Phi$ give precisely the maximizing planes.
\end{theorem}

\begin{proof}
In the interior of each triangle, the $r_i$ are positive and
radial projection gives smooth coordinates for the views. Differentiating
$\log\Phi = \log d_G + \tfrac12\log\tau - 2\log D$ in the two directions
$w_j$ gives the last two equations after clearing denominators.
Since all denominators are positive, the retained solutions give
precisely the critical planes, including all maximizing planes
by Theorem~\ref{thm_hex}.

It suffices to prove that the complex solutions with
$\tau D r_1r_2r_3\ne0$ are isolated. The five equations have
degrees at most $2,2,2,5,5$, so B\'ezout's inequality for isolated
solutions~\cite[Theorem~8.4.6]{TaoBezout} gives at most
$2^3\cdot5^2 = 200$ such solutions per triangle. Negating all three
$r_i$ preserves the equations. At most $100$ solutions per triangle
can therefore have all $r_i>0$, giving at most $400$ critical planes.

To prove isolation, extend the dot product bilinearly over $\mathbb C$.
Let $n = \operatorname{sgn}(\det G)(p f_1 + q f_2 + f_3)$, so that
$n\cdot v = d_G$ and $n$ is perpendicular to $w_1,w_2$. Choose
$z^2 = \tau$ and write
\[
 u = v/z,\qquad \rho_i = r_i/z,\qquad \ell = \sum_i\rho_i,\qquad
 N = n\cdot u = d_G/z,\qquad c = \ell^2/N.
\]
We have $u\cdot u = 1$ and $\rho_i^2 = u\cdot A_i u$.
By the last two equations of \eqref{eq_critical_system}, the
vector $2\sum_i A_i u/\rho_i - \ell u$ is perpendicular to $w_1,w_2$,
so it is parallel to $n$. Its dot product with $u$ is $\ell$,
so the vector equals $(\ell/N)n$. Multiplying by $\ell$ yields
\begin{equation}
\label{eq_complex}
 \ell^2 u = 2\ell\sum_i A_i u/\rho_i - cn.
\end{equation}
Since $z = d_G/N$, the variables $u,\rho_1,\rho_2,\rho_3$ determine
the original solution.

We first show that $c$ takes only finitely many values.
On the quadric $u\cdot u = 1$, the equations for $\rho_i$ define
smooth local functions of $u$ wherever $\rho_i\ne0$. At a solution,
take the dot product of \eqref{eq_complex} with any tangent vector
$du$. Since $u\cdot du = 0$ and $\rho_i\,d\rho_i = (A_i u)\cdot du$,
we obtain $2\ell\,d\ell = c\,dN$. Thus, every solution is a critical
point of $\ell^2/N$ on the manifold of pairs $(u,\rho)$ with
$N\ell\rho_1\rho_2\rho_3\ne0$. By Sard's theorem applied over the
reals, these values of $c$ have measure zero in $\mathbb C$.

With $c$ included as a variable, clearing denominators gives
polynomial equations and nonvanishing conditions. These define
a constructible set. By Chevalley's
theorem~\cite{Chevalley}, its projection onto any coordinate line
is finite or has finite complement in $\mathbb C$. Since the values of
$c$ have measure zero, there are only finitely many.

Fix such a $c$. Since $u$ determines each $\rho_i$ up to sign,
infinitely many solutions would give infinitely many values of
some coordinate of $u$. By Chevalley's theorem, we could then
choose solutions with $T = (\sum_i|u_i|^2)^{1/2}\to\infty$.
Passing to a subsequence and using
$\rho_i^2 = \norm{h_i}^2 - (h_i\cdot u)^2$ gives
\[
 u/T\to w\ne0,\qquad w\cdot w = 0,\qquad
 \rho_i/T\to\sigma_i\,\mathrm i\,(h_i\cdot w),
 \qquad \mbox{where }\sigma_i = \pm1\mbox{ and }\mathrm i^2 = - 1.
\]
Since $\ell^2 = cN = O(T)$, summing the last limits gives
$w\cdot\sum_i\sigma_i h_i = 0$. The real and imaginary parts of $w$
are orthogonal and have the same nonzero length. Thus, the real
vectors perpendicular to $w$ form a line, spanned by
$\sum_i\sigma_i h_i$. By linear independence, no $h_i$ belongs to
that line. Thus, each $\rho_i/T$ has a nonzero limit and
$\sum_i A_i u/\rho_i$ stays bounded.

Taking norms in \eqref{eq_complex} gives $|\ell|^2 T = O(\sqrt T)$,
so $\ell\to0$ and $N = \ell^2/c\to0$. Taking the dot product with
$n$ and passing to the limit gives $0 = - c\norm n^2$, impossible
since $c\ne0$ and $n$ is real and nonzero. This proves finiteness.
\end{proof}

If the entries of $G$ are algebraic, we can isolate the retained
real solutions and compare their values of $\Phi$.

\section{Effect of small shears on the roundest shadow}
\label{section_small}

Fix $\lambda>0$. Let $R_\lambda$ and $R$ denote roundness before
and after the shear. From now on, $\varepsilon = \sqrt{a^2 + b^2}$
is half the shift length.

\subsection{Maximizing planes before the shear}
By \cite[Theorem~5.3]{deformedcube}, the four maximizing planes
of $B_\lambda$ have unit normals
\begin{equation}
\label{eqn_old}
 u_{pq} = \frac{(p,q,t_\lambda)}{\sqrt{2 + t_\lambda^2}},
 \qquad \mbox{where }p,q\in\{ - 1,1\}.
\end{equation}
To find $t_\lambda$, let $u(t) = (1,1,t)/\sqrt{2 + t^2}$ for $t\ge0$.
Then
\begin{equation}
\label{eqn_F}
 F_\lambda(t) = R_\lambda(u(t))
 = \frac{\pi(2\lambda + t)\sqrt{2 + t^2}}
 {(2\sqrt{1 + t^2} + \sqrt2\lambda)^2}.
\end{equation}
The unique maximizer $t_\lambda$ of $F_\lambda$ depends smoothly
on $\lambda$ and satisfies $t_\lambda\ge1$, with equality only for
$\lambda = 1$~\cite[Proposition~4.1 and Section~4.3]{deformedcube}.
Thus, $M(\lambda) = F_\lambda(t_\lambda)$. At each maximum, the Hessian
on the sphere is negative definite~\cite[Proposition~5.1]{deformedcube}.

\subsection{Bounds on the change in maximizing directions}
\label{sec_distance}
Let $d_\lambda(u)$ be the distance to the nearest maximizing
normal of the original box,
\[
 d_\lambda(u) = \min_{p,q,\sigma\in\{ - 1,1\}}\norm{u - \sigma u_{pq}}.
\]

Adukoori et al.~\cite[Theorem~6.6 and Corollary~6.7]{deformedcube}
give constants $c_\lambda, C_\lambda>0$ such that
\begin{equation}
\label{eqn_unsheared_stability}
 c_\lambda d_\lambda(u)^2
 \leq M(\lambda) - R_\lambda(u)
 \leq C_\lambda d_\lambda(u)^2,
 \qquad \mbox{where }u\in S^2.
\end{equation}
\begin{proposition}
\label{prop_distance}
Let $\underline{D}_\lambda = 1 + \min\{1,\lambda\}$ and
$K_\lambda = \pi\sqrt2/\underline{D}_\lambda^2 + 2m_6/\underline{D}_\lambda$.
For any shear and every $u\in S^2$,
\begin{equation}
\label{eq_uniform_change}
 |R(u) - R_\lambda(u)|\leq K_\lambda\varepsilon,\qquad
 |M_\lambda(a,b) - M(\lambda)|\leq K_\lambda\varepsilon.
\end{equation}
Thus,
\begin{equation}
\label{eq_sheared_loss}
 c_\lambda d_\lambda(u)^2 - 2K_\lambda\varepsilon
 \leq M_\lambda(a,b) - R(u)
 \leq C_\lambda d_\lambda(u)^2 + 2K_\lambda\varepsilon.
\end{equation}
In particular, every maximizing direction $u_*$ of the sheared box
satisfies
\begin{equation}
\label{eq_localize}
               d_\lambda(u_*)\leq\sqrt{\frac{2K_\lambda\varepsilon}{c_\lambda}}.
\end{equation}
\end{proposition}

\begin{proof}
Let $N_\lambda,D_\lambda$ be the values of $N,D$ before the
shear. By \eqref{eq_N} and \eqref{eq_D},
\[
 |N - N_\lambda|\le |u_3|(|a| + |b|)\le\sqrt2\,\varepsilon,\qquad
 |D - D_\lambda|\le\norm{P_u(a,b,0)}\le\varepsilon.
\]
Using $\sqrt{1 - s^2}\ge1 - s^2$ for $|s|\le1$ gives
$D_\lambda\ge1 + u_3^2 + \lambda(1 - u_3^2)\ge\underline{D}_\lambda$.

Let $E = \max\{D,D_\lambda\}$. We multiply the difference of the
quotients by $E^2$ and bound the quotient with the smaller
denominator by $m_6$. This gives
\[
 E^2|R(u) - R_\lambda(u)|
 \le \pi|N - N_\lambda| + m_6|D^2 - D_\lambda^2|
 \le (\pi\sqrt2 + 2m_6E)\varepsilon.
\]

We obtain the first bound in \eqref{eq_uniform_change} by
dividing by $E^2$ and using $E\ge\underline{D}_\lambda$.
The second follows since the two maxima differ by at most
$\max_{u\in S^2}|R(u) - R_\lambda(u)|$. Combining these bounds
with \eqref{eqn_unsheared_stability} gives \eqref{eq_sheared_loss}. At $u = u_*$, the deficit vanishes,
so \eqref{eq_localize} follows.
\end{proof}

\subsection{Maximizing planes after a small shear}
We improve \eqref{eq_localize} to a linear bound.
The implicit constants may depend on $\lambda$.

\begin{theorem}
\label{thm_small}
With $t = t_\lambda$, let
\begin{equation}
\label{eq_kappa}
 \kappa_\lambda = t\left(\frac{1}{\lambda + \sqrt{2(1 + t^2)}}
                         - \frac{1}{2\lambda + t}\right).
\end{equation}
As $(a,b)\to(0,0)$,
\begin{equation}
\label{eqn_exp}
M_\lambda(a,b) = M(\lambda)\bigl(1 + |\kappa_\lambda|(|a| + |b|)
            + O(\varepsilon^2)\bigr).
\end{equation}
The coefficient $\kappa_\lambda$ has the same sign as $\lambda - 1$.
Every maximizing direction $u_*$ satisfies $d_\lambda(u_*) = O(\varepsilon)$.

For $\lambda\ne1$, the following statements hold for all
sufficiently small nonzero shears.
\begin{enumerate}
\item
\label{item_one_plane_max_round}
If $ab\ne0$, precisely one plane maximizes roundness.
Its unit normal with positive third coordinate is
$u_{pq} + O(\varepsilon)$, where $p,q$ are the signs of $a,b$
for $\lambda>1$ and the opposite signs for $\lambda<1$.
\item
\label{item_two_planes_max_round}
If one component of the shift is zero, precisely two planes
maximize roundness.
\end{enumerate}
\end{theorem}

\begin{proof}
By Lemma~\ref{lem_continuation}, the normals $u_{pq}$ in
\eqref{eqn_old} continue to local maxima $u_{pq}(a,b)$ depending
analytically on $\lambda,a,b$. These include all maximizing
normals up to sign, and
$\norm{u_{pq}(a,b) - u_{pq}} = O(\varepsilon)$.

To compare the four values, let
\begin{equation}
\label{eq_logbranch}
 W_\lambda(a,b) = \log\frac{R(u_{ + + }(a,b))}{M(\lambda)}.
\end{equation}
Interchanging the horizontal axes shows that $W_\lambda$ is
symmetric in $a,b$. The map $(x,y,z)\mapsto(px,qy,z)$ takes
$B_{\lambda,a,b}$ to $B_{\lambda,pa,qb}$. By local uniqueness,
it takes $u_{pq}(a,b)$ to $u_{ + + }(pa,qb)$. Thus, the four
logarithmic ratios are $W_\lambda(pa,qb)$.

We first differentiate $W_\lambda$ at zero shear. Since $u_{ + + }$
is a critical point of $R_\lambda$, the chain rule allows us to
hold the normal fixed in this calculation.
With $n = \sqrt{2 + t^2}$ and $d = \sqrt{1 + t^2}$,
\eqref{eq_N} and \eqref{eq_D} give
\[
 \begin{aligned}
 N & = \frac{2\lambda + t}{n}, \quad & N_a = N_b & = - \frac{t}{n}, \quad &
 D & = \frac{2d + \sqrt2\lambda}{n}, \quad & D_a = D_b & = - \frac{t}{\sqrt2\,n}.
 \end{aligned}
\]
Thus, both partial derivatives of $W_\lambda$ at the origin equal
$N_a/N - 2D_a/D = \kappa_\lambda$, giving
\[
 W_\lambda(pa,qb) = \kappa_\lambda(pa + qb) + O(\varepsilon^2)
\]
uniformly over the four sign pairs. Taking the largest value
and exponentiating gives \eqref{eqn_exp}.

By \eqref{eq_kappa}, $\kappa_\lambda$ has the sign of
$f(\lambda) = \lambda + t - \sqrt2\,d$. At $t = t_\lambda$,
\eqref{eqn_F} gives
\[
 0 = (\log F_\lambda)'(t) = \frac1{2\lambda + t} + \frac{t}{2 + t^2}
           - \frac{4t}{d(2d + \sqrt2\lambda)}.
\]
If $f(\lambda) = 0$, substituting $\lambda = \sqrt2\,d - t$ and multiplying
by $(2\lambda + t)(2 + t^2)$ gives $2 - 2\sqrt2\,t/d = 0$. Hence
$1 + t^2 = 2t^2$, so $t = \lambda = 1$. Conversely, $t_1 = 1$ gives $f(1) = 0$.
Since $t_\lambda$ has a smooth minimum at $1$, $t'_1 = 0$ and
$f'(1) = 1$. Thus, $f$ changes sign only at $1$, from negative to
positive.

For $\lambda\ne1$, both partial derivatives of $W_\lambda$ retain
the sign of $\kappa_\lambda$ near the origin. Thus, a nonzero $a$
forces $p = \operatorname{sgn}(\kappa_\lambda a)$, and a nonzero $b$
forces $q = \operatorname{sgn}(\kappa_\lambda b)$. This proves
part~\eqref{item_one_plane_max_round}. If one component vanishes,
either sign for that component gives the same value. The two
normals lie near distinct $u_{pq}$ and have positive third
coordinates, so they give distinct planes. This proves
part~\eqref{item_two_planes_max_round}.
\end{proof}

\begin{corollary}
\label{cor_minmax}
At $(a,b) = (0,0)$, the function $M_\lambda$ has a strict local
minimum if $\lambda\ne1$ and a strict local maximum if $\lambda = 1$.
\end{corollary}

\begin{proof}
For $\lambda\ne1$, the term $|\kappa_\lambda|(|a| + |b|)$
is at least $|\kappa_\lambda|\varepsilon$ and thus dominates
the $O(\varepsilon^2)$ error in \eqref{eqn_exp} for small $\varepsilon>0$.
For $\lambda = 1$, Theorem~\ref{thm_regular} gives $M_1(a,b)<m_6$
whenever $0<\varepsilon<2$.
\end{proof}

\section{Multiple maximizing planes and optimal directions of the shift}
\label{sec_ties}

By Theorem~\ref{thm_hex} and \eqref{eq_N}, every maximizing
normal has $u_3\ne0$. We choose the sign so that $u_3>0$.

\subsection{Shifts along an axis and near a diagonal}

\begin{proposition}
\label{prop_axis}
If $ab = 0$, at least two distinct projection planes maximize
roundness for $B_{\lambda,a,b}$.
\end{proposition}

\begin{proof}
By symmetry, suppose $a = 0$. Then the first term in \eqref{eq_N}
is $\lambda|u_1|$, which is nonzero at any maximizing normal. Reflection in the $yz$ plane
preserves the box, so $( - u_1,u_2,u_3)$ gives a second maximizing plane.
\end{proof}

\begin{proposition}
\label{prop_axis_diagonal}
For each $\lambda>1$ and every sufficiently small real $d$,
there is an $r\in(\lambda - 1,\lambda + 1)$ for which $B_{\lambda,a,b}$
has at least two maximizing planes, where $a = r + d$ and $b = r - d$.
\end{proposition}

\begin{proof}
Let $\Psi(r,d)$ be the maximum of $\Phi$ on $T_{ + + }$ minus its
maximum over the other three faces. This difference is continuous
since \eqref{eqn_point} parametrizes each face by the same compact
triangle and $\Phi$ is continuous in all variables.

For $d = 0$ and $r = \lambda\pm1$, Theorem~\ref{thm_regular} gives
the unique maximizing normal $(1,1,1)/\sqrt3$ with $u_3>0$.
The first two expressions inside the absolute values in
\eqref{eq_N} both equal $(\lambda - r)/\sqrt3$. Thus, the normal
corresponds to a point of $T_{ + + }$ at $r = \lambda - 1$ and of
$T_{ - - }$ at $r = \lambda + 1$. Hence,
\[
 \Psi(\lambda - 1,0)>0,\qquad \Psi(\lambda + 1,0)<0.
\]
By continuity, both inequalities still hold for small $|d|$.
Thus, $\Psi(r,d) = 0$ for some $r$ between the endpoints.
At this $r$, $T_{ + + }$ and at least one other face give distinct
maximizing planes by Proposition~\ref{prop_triangle}.
If $0<|d|<\lambda - 1$, both components are positive and unequal.
\end{proof}

\subsection{Classification of maximizing planes near the cube}
\label{sec_near_cube}

Even when the height and shift vary together near the cube,
we can find all global maxima by comparing the four values
$W_\lambda(pa,qb)$ in \eqref{eq_logbranch} (Theorem~\ref{thm_four}).
Since $t_1 = 1$ and $t'_1 = 0$, \eqref{eq_kappa} gives
\begin{equation}
\label{eq_kappa_cube}
 \kappa_\lambda = \frac{\lambda - 1}{9} + O((\lambda - 1)^2).
\end{equation}

\begin{lemma}
\label{lem_cube_expansion}
At $\lambda = 1$, we have
\begin{equation}
\label{eq_cube_expansion}
 W_1(a,b) = - \frac{a^2 - ab + b^2}{9}
      + \frac{(a + b)(7a^2 - 16ab + 7b^2)}{54} + O(\varepsilon^4).
\end{equation}
\end{lemma}

\begin{proof}
Write $w = (1 + \xi,1 + \eta,1)$ and $u = w/\norm w$.
Let $d = a - b$ and $m = a + b$. For small parameters, \eqref{eqn_R} gives
\[
 \frac{R(u)}{\pi}
 = \frac{(3 + \xi + \eta - m) \norm w}
 {\bigl(\sqrt{1 + (1 + \xi)^2}
 + \sqrt{1 + (1 + \eta)^2}
              + \norm{w\times h_3}\bigr)^2}.
\]
The Taylor polynomial of $\log(R(u)/m_6)$ through degree two is
\[
 - \frac{a^2 - ab + b^2}{9}
 - \frac{(\xi - d)^2 - (\xi - d)(\eta + d) + (\eta + d)^2}{18}.
\]
This quadratic has a nondegenerate maximum at $(d, - d)$.
There, the gradient of the logarithm in $\xi,\eta$ is
$O(\varepsilon^2)$. By the implicit function theorem, the nearby
critical point is $(d, - d) + O(\varepsilon^2)$. Taylor's formula
at that point shows that evaluating the logarithm at $(d, - d)$
changes its value by only $O(\varepsilon^4)$.

At $(d, - d)$, we have $\norm w^2 = 3 + 2d^2$ and
$\norm{w\times h_3}^2 = (1 - b)^2 + (1 - a)^2 + d^2(1 - m)^2$.
The sum of the three lengths in the denominator, divided by $\sqrt2$,
is $3 - m/2 + 5d^2/8 - 5md^2/16 + O(\varepsilon^4)$.
Thus, the cubic term of the logarithm is
$m(15d^2 - m^2)/108$, which gives \eqref{eq_cube_expansion}.
\end{proof}

\begin{corollary}
\label{cor_sharp}
For the cube,
\[
 1 - \frac{M_1(a,b)}{m_6}
   = \frac{a^2 - |ab| + b^2}{9} + O(\varepsilon^3).
\]
For fixed $\varepsilon$, the leading loss ranges from
$\varepsilon^2/18$ along a diagonal to $\varepsilon^2/9$
along an axis.
\end{corollary}

\begin{proof}
Among the four values $W_1(pa,qb)$, the quadratic term in
\eqref{eq_cube_expansion} is largest when $pqab = |ab|$.
The error is $O(\varepsilon^3)$ for all four choices.
Exponentiating gives the formula. The extreme values follow
from $0\le|ab|\le\varepsilon^2/2$.
\end{proof}

\begin{theorem}
\label{thm_near_cube}
Near $(\lambda,a,b) = (1,0,0)$, there is a real analytic function
\begin{equation}
\label{eq_tie_surface}
 \Lambda(a,b) = 1 - \frac{7a^2 - 16ab + 7b^2}{6} + O(\varepsilon^4).
\end{equation}
For $ab\ne0$, there are two maximizing planes if
$\lambda = \Lambda(|a|,|b|)$ and one otherwise.
These counts double for a nonzero shift along an axis.
With no shift, there are four.
\end{theorem}

\begin{proof}
By reflection, we may assume $a,b\ge0$.
For $ab>0$, we first show that neither $( + , - )$ nor $( - , + )$
maximizes $W_\lambda(pa,qb)$. Let
\[
 E(x,y) = \frac{W_\lambda(x,y) - W_\lambda( - x,y)}{2x}
\]
for $x\ne0$ and extend $E$ by continuity to $x = 0$. The resulting
function is analytic and even in $x$.
By \eqref{eq_kappa} and Lemma~\ref{lem_cube_expansion},
\[
 E(x,y) = \kappa_\lambda + \gamma_\lambda y + O(x^2 + y^2),
 \qquad \gamma_\lambda = \partial_a\partial_b W_\lambda(0,0),
 \qquad \gamma_1 = 1/9.
\]
The error is uniform for $\lambda$ near $1$. If $W_\lambda(a, - b)$
were largest, comparison with $W_\lambda( - a, - b)$ and $W_\lambda(a,b)$
would give $E(a, - b)\ge0$ and $E(b,a)\le0$, respectively.
But $\gamma_\lambda\ge1/18$ near $\lambda = 1$ and $a + b\ge\varepsilon$, so
\[
 E(b,a) - E(a, - b) = \gamma_\lambda(a + b) + O(\varepsilon^2)>0
\]
for small $\varepsilon>0$, a contradiction. Interchanging $a,b$
excludes $W_\lambda( - a,b)$.

To compare the two remaining values, let
\[
 J(\lambda,a,b)
 = \frac{W_\lambda(a,b) - W_\lambda( - a, - b)}{2(a + b)}.
\]
By symmetry, $W_\lambda(a, - a) = W_\lambda( - a,a)$, so $J$ extends
analytically across $b = - a$. We have $J(\lambda,0,0) = \kappa_\lambda$,
with $\kappa_1 = 0$ and $\kappa'_1 = 1/9$ by \eqref{eq_kappa_cube}.
The implicit function theorem gives a unique nearby solution
$\lambda = \Lambda(a,b)$ of $J = 0$.

Interchanging $a,b$ or reversing both signs leaves $J$ and hence
$\Lambda$ unchanged. The sign symmetry rules out terms of odd
total degree in $a,b$.
By \eqref{eq_cube_expansion},
the quadratic term of $J(1,a,b)$ is $(7a^2 - 16ab + 7b^2)/54$.
Multiplying by $ - 1/\kappa'_1 = - 9$ gives the quadratic term in
\eqref{eq_tie_surface}.

For $a + b>0$, the sign of $J$ determines the larger value.
Since $\partial_\lambda J>0$ nearby, $( + , + )$ maximizes for
$\lambda>\Lambda(a,b)$ and $( - , - )$ for $\lambda<\Lambda(a,b)$.
At equality, both maximize.
If $a>0$ and $b = 0$, the two choices of $q$ give distinct planes
of equal roundness for each $p$. This doubles the counts.
Symmetry covers the other axis, and \eqref{eqn_old} covers zero shear.
\end{proof}

\begin{corollary}
\label{cor_cube_ties}
For a sufficiently small nonzero shear of the cube, let
$r = \max\{|a|,|b|\}$ and $s = \min\{|a|,|b|\}$. There are precisely two
maximizing planes if $s = 0$ or $s = r\,\tau(r)$, where $\tau$ is
analytic near zero and
\[
                \tau(r) = \frac{8 - \sqrt{15}}7 + O(r^2).
\]
Otherwise, the maximizing plane is unique.
\end{corollary}

\begin{proof}
For $0\le t\le1$, the function $(\Lambda(r,rt) - 1)/r^2$ extends
analytically to $r = 0$ with value $ - (7 - 16t + 7t^2)/6$.
This polynomial has positive derivative and a unique zero at
$(8 - \sqrt{15})/7$. For small $r$, the derivative stays positive
and the endpoint values have opposite signs. The implicit
function theorem gives an analytic zero $\tau(r)$, even in $r$
since $\Lambda( - r, - rt) = \Lambda(r,rt)$. By
Theorem~\ref{thm_near_cube}, the axis gives two planes since
$\Lambda(r,0)<1$ for small $r>0$. For $s>0$, there are two
precisely when $s/r = \tau(r)$.
\end{proof}

\subsection{Best direction for a shift of fixed length}

\begin{theorem}
\label{thm_orientation}
Fix $\lambda>0$. For every sufficiently small $\varepsilon>0$,
the function
\[
 \theta\longmapsto M_\lambda(\varepsilon\cos\theta,
                              \varepsilon\sin\theta)
\]
is strictly increasing on $[0,\pi/4]$. Thus, the maximum roundness
is smallest for shifts parallel to a side and largest for shifts
parallel to a diagonal. The same upper bound on $\varepsilon$ works
for all $\lambda$ in any fixed compact subinterval of $(0,\infty)$.
\end{theorem}

\begin{proof}
Let $(a,b) = \varepsilon(\cos\theta,\sin\theta)$ and
$W^\sigma(a,b) = W_\lambda(\sigma a,\sigma b)$ for $\sigma = \pm1$.
For small $\varepsilon$, $\log(M_\lambda(a,b)/M(\lambda))$
is the larger of $W^ + $ and $W^ - $. Near $\lambda = 1$, this
follows from the proof of Theorem~\ref{thm_near_cube}. For
$\lambda_0\ne1$, both partial derivatives of $W_{\lambda_0}$ at
the origin equal $\kappa_{\lambda_0}\ne0$ by the proof of
Theorem~\ref{thm_small}. By continuity, both partial derivatives
of $W_\lambda$ have this sign near $(\lambda_0,0,0)$. Since
$a,b\ge0$, the largest value is $W^ + $ if $\lambda_0>1$
and $W^ - $ if $\lambda_0<1$.

Let $\alpha_\lambda = \tfrac12\partial_a^2 W_\lambda(0,0)$.
By symmetry in $a,b$,
\[
 W^\sigma = \sigma\kappa_\lambda(a + b) + \alpha_\lambda(a^2 + b^2)
                  + \gamma_\lambda ab + O(\varepsilon^3).
\]
The angular derivative $a\partial_b W^\sigma - b\partial_a W^\sigma$
is analytic and vanishes on $a = b$. Factoring out $a - b$ gives
\[
 \frac{dW^\sigma}{d\theta}
  = (a - b)\bigl(\sigma\kappa_\lambda
                     + \gamma_\lambda(a + b) + O(\varepsilon^2)\bigr),
\]
uniformly for nearby heights. If $W^\sigma\ge W^{ - \sigma}$, then
$\sigma\kappa_\lambda\ge - C\varepsilon^2$ by the expansion and
$a + b\ge\varepsilon$. Near $\lambda = 1$, the bound
$\gamma_\lambda\ge1/18$ from the proof of Theorem~\ref{thm_near_cube}
makes the expression in parentheses positive for small $\varepsilon$.
Near any $\lambda_0\ne1$,
the same conclusion follows since $\sigma\kappa_\lambda = |\kappa_\lambda|$
is bounded away from zero.

At every $\theta<\pi/4$, a maximizing branch increases immediately
to the right. Thus, on each closed subinterval, only the right
endpoint can give the largest value. This proves strict increase.
A finite cover gives uniformity on compact height intervals.
\end{proof}

\section{Uniqueness for families of sheared boxes}
\label{sec_compute}

\subsection{Averaging can decrease roundness}
For an unsheared box, a unit normal $u$ with nonnegative
coordinates satisfies $R_\lambda(\bar u)\ge R_\lambda(u)$, where
\[
 m = \tfrac12(u_1 + u_2),\qquad \bar u = (m,m,\sqrt{1 - 2m^2}).
\]
Equality holds precisely when $u_1 = u_2$
\cite[Theorem~5.5]{deformedcube}. A shear can reverse this inequality.

\begin{example}
\label{ex_average}
For $B_{1,1,0}$, consider
\[
 u(h) = \frac{(1 - h,1 + h,\sqrt{1 - 2h^2})}{\sqrt3},\qquad \mbox{where }0\le h<1/\sqrt2.
\]
Averaging gives $\bar u = u(0) = (1,1,1)/\sqrt3$, whose shadow is a
parallelogram. For small $h>0$, the shadow along $u(h)$ is a
hexagon and \eqref{eq_N} gives $N(u(h)) = 2(\sqrt{1 - 2h^2} + h)/\sqrt3$.
In \eqref{eq_D}, the first two lengths have opposite derivatives
at zero, and the third has derivative $\sqrt{2/3}$. Since
$D(u(0)) = \sqrt6$,
\[
 \left.\frac{d}{dh}\log R(u(h))\right|_{h = 0^ + }
 = 1 - 2\frac{\sqrt{2/3}}{\sqrt6} = \frac13>0.
\]
Thus, averaging decreases roundness for small $h>0$.
\end{example}

\subsection{Number of maximizing planes for tall boxes}

\begin{lemma}
\label{lem_preferred_signs}
Suppose $f$ is twice continuously differentiable near $0$ in $\R^3$,
$f( - z) = f(z)$, and all mixed second derivatives
$\partial_i\partial_j f(0)$ with $i\ne j$ are negative.
Fix the absolute values of the coordinates sufficiently close to
zero. Then $f$ is smallest precisely when all nonzero coordinates
have the same sign.
\end{lemma}

\begin{proof}
We write a vector with both signs as $x - y$, where $x,y$ are nonzero,
nonnegative, and have disjoint supports. For $g(s,t) = f(sx + ty)$,
we have $g_{st} = x^\trans\nabla^2 f(sx + ty)y<0$ on $[ - 1,1]^2$
when $x$ and $y$ are small. Integrating over the square and using
$f( - z) = f(z)$ gives $2(f(x + y) - f(x - y))<0$.
\end{proof}

In \eqref{eqn_point}, let
\[
 d = 1/\lambda,\qquad \alpha = a/\lambda,\qquad \beta = b/\lambda,
 \qquad w = 1 - s - t.
\]
For each pair of signs $p,q$, let
\begin{align*}
 X & = ds + p\alpha w,& Y & = dt + q\beta w,& J & = q\beta s - p\alpha t,\\
 U & = \sqrt{w^2 + X^2},& V & = \sqrt{w^2 + Y^2},&
 W & = \sqrt{s^2 + t^2 + J^2}.
\end{align*}
Here, $U,V,W$ are $r_2(v),r_1(v),r_3(v)$ divided by $\lambda$,
respectively. Thus, $S = U + V + W = D(v)/\lambda$ and
$Z = \sqrt{w^2 + X^2 + Y^2} = \norm v/\lambda$.
By \eqref{eqn_triangles}, finding the roundest shadow amounts to
minimizing
\begin{equation}
\label{eq_inverse_roundness}
 F_{pq}(s,t) = \frac{S^2}{Z} = \frac{\pi}{R_G(v/\norm v)}
\end{equation}
over the four triangles.

\begin{theorem}
\label{thm_tall}
There is a constant $\eta>0$ such that whenever
$\max\{1,|a|,|b|\}<\eta\lambda$, the box $B_{\lambda,a,b}$
has one maximizing plane if $ab\ne0$, two if only one component
of the shift vanishes, and four if both vanish.
All these maxima are nondegenerate.
\end{theorem}

\begin{proof}
On the closed triangle, $S\ge2w + \sqrt{s^2 + t^2}\ge1/\sqrt2$.
Thus, as $(d,\alpha,\beta)\to0$, the reciprocal $Z/S^2$ converges
uniformly to a function that vanishes on $w = 0$.
For $w>0$, let $x = s/w$,
$y = t/w$, and $r = \sqrt2 - 1$. On each face, $F_{pq}$ has the same
limit
\[
 F_0 = \frac{(2 + \sqrt{x^2 + y^2})^2}{1 + x + y}
 \ge \frac{(2 + (x + y)/\sqrt2)^2}{1 + x + y}
 = 4\sqrt2 - 2 + \frac{(x + y - 2r)^2}{2(1 + x + y)}.
\]
The inequality is strict unless $x = y$, so $(r,r)$ is the unique
minimizer. Near this point, the difference between the first
two expressions is a smooth positive multiple of $(x - y)^2$.
Together with the $(x + y - 2r)^2$ term, this gives a positive definite
Hessian. By uniform convergence of the reciprocals, every
minimizer of $F_{pq}$ lies near $(x,y) = (r,r)$ for small parameters.
The implicit function theorem gives a unique nondegenerate
minimum on each face, depending analytically on the parameters.

The formulas for $S$ and $Z$ allow either sign of $d$.
Let $f(d,\alpha,\beta)$ be the logarithm of the minimum on $T_{ + + }$.
On $T_{pq}$, the corresponding value is $f(d,p\alpha,q\beta)$.
Replacing $(d,\alpha,\beta)$ by $( - d, - \alpha, - \beta)$ leaves
$F_{ + + }$ and its unique minimizer unchanged. Thus, the minimizer
has no linear term, so $(x,y) = (r,r) + O(\delta^2)$, where
$\delta = \norm{(d,\alpha,\beta)}$. By stationarity, evaluating
at $(r,r)$ changes the minimum by only $O(\delta^4)$. There,
with $E = (rd + \alpha)^2 + (rd + \beta)^2$,
\[
 \frac{S}{w} = 2 + \sqrt2r + \frac{E}{2}
       + \frac{r(\alpha - \beta)^2}{2\sqrt2} + O(\delta^4),
 \qquad
 \frac{Z}{w} = 1 + \frac{E}{2} + O(\delta^4).
\]
Thus,
\[
 f(d,\alpha,\beta) = \log(4\sqrt2 - 2)
 - \frac{\sqrt2r}{2 + \sqrt2r}(rd + \alpha)(rd + \beta) + O(\delta^4).
\]
All three mixed second derivatives at the origin are negative.
Since $d>0$, Lemma~\ref{lem_preferred_signs} selects precisely
the faces with $pa\ge0$ and $qb\ge0$. Each gives one plane
by Proposition~\ref{prop_triangle}. Since radial projection is a
local diffeomorphism in the interior of each face, the maxima
are nondegenerate.
\end{proof}

\filbreak
\subsection{Bounds for unequal displacements}

\begin{lemma}
\label{lem_uniform_box}
Suppose $\lambda\ge1$ and $1/4\le 2b\le a\le5/8$. Then
$F_{ + + }(1/4,1/4)<15/4$, and every global minimizer over the four
triangles lies on $T_{ + + }$ in the rectangle
\[
 K = [3/16,7/16]\times[3/16,11/32].
\]
Let $G_c = S^2 - cZ$ on $T_{ + + }$. Throughout $K$, the Hessian
of $G_{15/4}$ with respect to $s,t$ satisfies
\begin{equation}
\label{eq_uniform_curvature}
 h^\trans \nabla^2 G_{15/4}\,h\ge \frac1{16}\norm h^2,
 \qquad \mbox{where }h\in\R^2.
\end{equation}
\end{lemma}

\begin{theorem}
\label{thm_unique_unequal}
Suppose $\lambda\ge1$ and, after interchanging the horizontal
axes if necessary,
\[
             \frac14\le 2|b|\le |a|\le\frac58.
\]
Then $B_{\lambda,a,b}$ has a unique maximizing plane, and the
maximum is nondegenerate. The plane remains unique and varies
analytically under small changes in the generators.
\end{theorem}

\begin{proof}
Reflecting the box if necessary, we may assume $a,b>0$.
By Lemma~\ref{lem_uniform_box}, the minimum $m$ is less than
$15/4$ and all minimizers lie in $K$ on $T_{ + + }$. As the norm
of an affine function, $Z$ is convex. Thus,
$G_m = G_{15/4} + (15/4 - m)Z$ satisfies \eqref{eq_uniform_curvature}.
Since $G_m = Z(F_{ + + } - m)$ is nonnegative and strictly convex
on $K$, its zero is unique. This zero lies inside $T_{ + + }$,
so $\nabla F_{ + + } = 0$ and $\nabla^2G_m = Z\nabla^2F_{ + + }$ there.
Thus, $\nabla^2F_{ + + }$ is positive definite. The result follows
from \eqref{eq_inverse_roundness} and Lemma~\ref{lem_continuation}.
\end{proof}

\begin{corollary}
\label{cor_unequal_bounds}
For the box of height $2$ with shift $(1,1/2)$, the unique
maximizing plane corresponds to a point $(s,t)$ of $T_{ + + }$ with
\[
 \norm{(s,t) - (0.35766,0.26513)}<1/1000,\qquad
 0.28337\pi<M_1(1/2,1/4)<0.28338\pi.
\]
\end{corollary}

\begin{proof}
Let $x_0 = (0.35766,0.26513)$ and $\mu = F_{ + + }(x_0)$.
Direct substitution gives
\[
 3.52893<\mu<3.52894,\qquad \norm{\nabla G_\mu(x_0)}<1/50000.
\]
Let $x$ minimize $F_{ + + }$ and let $\rho = \norm{x - x_0}$. The
Hessian bound applies along the segment from $x_0$ to $x$ in $K$
since $\mu<15/4$. As $G_\mu(x_0) = 0$, Taylor's inequality gives
\[
 0\ge G_\mu(x)\ge - \rho/50000 + \rho^2/32\ge - 8/50000^2.
\]
Thus, $\rho\le32/50000$. Let $m = F_{ + + }(x)$. Since
$Z\ge w\ge7/32$ on $K$, we have
$0\le\mu - m = - G_\mu(x)/Z(x)<2\cdot10^{ - 8}$.
Now $M_1(1/2,1/4) = \pi/m$ gives the stated bounds.
\end{proof}

\begin{proof}[Proof of Lemma~\ref{lem_uniform_box}]
We use interval arithmetic with $k = 1/\lambda^2$. Then
\[
 X^2 = k(s + pa w)^2,\qquad Y^2 = k(t + qb w)^2,\qquad
 J^2 = k(qb s - pa t)^2.
\]
We start with the parameter box
\[
 (s,t,a,b,k)\in [0,1]^2\times[1/4,5/8]\times[1/8,5/16]\times[0,1].
\]
We discard boxes lying entirely in $2b>a$ or in $s + t\ge1$
(see Proposition~\ref{prop_triangle}).

At $s = t = 1/4$ on $T_{ + + }$, we verify $S^2 - (15/4)Z<0$. We then
subdivide the parameter box on each face. On $T_{ + + }$, we keep
boxes whose $(s,t)$ coordinates lie entirely in $K$. We exclude
any remaining box if one of the following holds throughout it.
\begin{enumerate}
\item $S^2 - (15/4)Z>0$.
\item Either $\partial_s\log F_{pq}$ or $\partial_t\log F_{pq}$
has a strict sign, ruling out an interior minimum.
\item A point on $T_{ + + }$ gives a value strictly below $F_{pq}(s,t)$.
\end{enumerate}
We apply the last two tests only when $U,V,W,Z$ are each at
least $1/32$ throughout the box. For the last test, we first
compare different faces at the same
$(s,t)$. Since $k>0$ for every finite height, we can rationalize
differences of square roots and cancel $4k$. For instance, if
$p = - 1$, then $(U_{ + + } - U_{pq})/(4k) = asw/(U_{ + + } + U_{pq})$.

We can also fix a comparison point $(s_0,t_0)$ on $T_{ + + }$ for
each box $Q$ and let $r = F_{pq}(s,t)/F_{ + + }(s_0,t_0)$ at the same
$a,b,k$. If $c$ is the center of $Q$, the mean value theorem and
$\log r(c)\ge1 - 1/r(c)$ give
\[
 \log r(z)\ge 1 - \frac1{r(c)}
 + \inf_{\xi\in Q}\nabla\log r(\xi)\cdot(z - c),\qquad \mbox{where }z\in Q.
\]
We bound the five partial derivatives of $\log r$ using
$\nabla\log F_{pq} = 2\nabla S/S - \nabla Z/Z$. A positive lower bound
for $\log r$ proves the comparison.

On $K$, we verify that $\nabla^2G_{15/4} - I/16$ has positive
diagonal entries and positive determinant. For the lengths in
$S$ and $Z$, we use the following identity whenever $L$ is
nonzero and depends affinely on $s,t$.
\[
 \partial_h^2\norm L
 = \frac{\norm L^2\norm{\partial_h L}^2 - (L\cdot\partial_h L)^2}
      {\norm L^3}.
\]
We round interval endpoints outward to multiples of $2^{ - 26}$
and check square roots by squaring integers. For each unresolved
box, we bisect the first side of greatest weighted length and
check both halves. In the order $(s,t,a,b,k)$, the weights are
$(6,6,1,1,2)$ for the Hessian and $(4,4,1,1,2)$ otherwise.
Every branch ends within $50$ bisections.

To verify this lemma and Corollary~\ref{cor_unequal_bounds},
download the \href{https://drive.google.com/file/d/1l8rDus9EE9INYqffsu4iVePYFfQvSGjA/view?usp=sharing}{Python code}
listed under ``Roundest shadow of parallelepipeds'' at
\mbox{\url{https://sites.google.com/site/meeseongim/codes}}.
With Python~3.9 or later and NumPy installed, run
\verb|python roundest_shadows_parallelepipeds.py|.
\end{proof}

\newcommand{\etalchar}[1]{$^{#1}$}

\end{document}